\documentclass[preprint,11pt,numbers]{elsarticle}
\usepackage[T1]{fontenc}
\usepackage[paperwidth=192mm,paperheight=262mm,hmargin=18mm,top=18mm,bottom=19mm,headsep=6mm]{geometry}
\usepackage{amsmath,amssymb,amsthm,bm,booktabs,graphicx,microtype,ifpdf}
\usepackage{XCharter}
\usepackage{algorithm,algpseudocode,etoolbox,xcolor}
\usepackage[font=small,labelfont=bf,labelsep=period,justification=justified,singlelinecheck=false]{caption}
\definecolor{linkblue}{RGB}{0,93,140}
\usepackage[colorlinks=true,linkcolor=linkblue,citecolor=linkblue,urlcolor=linkblue]{hyperref}
\usepackage{ragged2e}
\makeatletter
\patchcmd{\pprintMaketitle}{\vskip36pt}{\vskip4pt}{}{}
\patchcmd{\pprintMaketitle}{\vskip18pt}{\vskip8pt}{}{}
\patchcmd{\subsection}{\itshape}{\upshape}{}{}
\def\ps@pprintTitle{\ps@plain}
\makeatother
\makeatletter
\patchcmd{\pprintMaketitle}{\hrule\vskip12pt}{\vskip12pt}{}{}
\patchcmd{\pprintMaketitle}{\hrule\vskip12pt}{\vskip12pt}{}{}
\patchcmd{\keyword}{\textit}{\textup}{}{}
\makeatother
\AtBeginEnvironment{thebibliography}{%
  \urlstyle{same}
  \setlength{\bibsep}{3pt plus 1pt minus 1pt}}
\setcitestyle{square,comma}

\ifpdf\DeclareGraphicsExtensions{.pdf}\else\DeclareGraphicsExtensions{.eps}\fi
\graphicspath{{figures/}}

\theoremstyle{definition}
\newtheorem{proposition}{Proposition}

\newcommand{\R}{\mathbb{R}}
\newcommand{\norm}[1]{\left\lVert #1\right\rVert}

\newcommand{\dd}{\,\mathrm{d}}

\journal{Journal of Computational Physics}
\newcommand{\AuditCount}{15}

\newcommand{\PairTotal}{15}
\newcommand{\MaxGap}{0.00777}
\newcommand{\TrainGap}{0.00906}
\newcommand{\RefField}{0.585}
\newcommand{\RefGoal}{0.143}
\newcommand{\ExcessMedian}{0.0741}
\newcommand{\BoundMedian}{7.42}
\newcommand{\PairedPlainWins}{8}
\newcommand{\PairedEqualWins}{6}

\newcommand{\DrivenRoundRange}{7.60--16.34}
\newcommand{\DrivenFieldRange}{0.393--0.613}

\begin{document}
\begin{frontmatter}
\title{Goal-oriented minimax collocation for multidimensional semilinear~waves}
\author{Runze Zhao}
\ead{z869711789@163.com}
\address{Henan University}
\hypersetup{pdfauthor={Runze Zhao}}
\begin{abstract}
In this study, we develop a minimax rule for sharing collocation points among several terminal observations of a semilinear wave. For each receiver, a backward adjoint weights the residual of a physics-informed neural network. We choose sampling probabilities that minimize the largest second moment of these scores after scaling by the receiver tolerances. A probability floor limits the importance weights, and a dual bound gives a numerical check on the allocation. Across three problems in two and three dimensions, the median worst second moment ranged from 3.3\% to 29.3\% of its value under uniform sampling. The ranking changed when we measured prediction errors after training. For the forced three-dimensional wave, equal weighting of absolute adjoint scores gave the lowest median receiver error, while minimax sampling gave the lowest median field error. Both findings held with a common goal penalty at four rounds and under a common time limit.
\end{abstract}
\end{frontmatter}

\section{Introduction}
A wave calculation may be used to predict just a few readings at a specified time. Suppose three receivers each record the average displacement over a small window. A disturbance that reaches the first window may miss the other two. Even within a single window, displacements of opposite sign can cancel. When one physics-informed neural network (PINN) supplies all three readings, the choice of collocation points must account for these differences within a common sampling budget.

In the PINN formulation of Raissi et al.~\cite{raissi}, the equation residual measures how closely the approximation satisfies the differential equation at a point. Its magnitude is a natural guide to where additional training may help. Nabian et al.~\cite{nabian} used importance sampling to draw such points more frequently. Wu et al.~\cite{wu} compared residual-based sampling and refinement across several equations. Tang et al.~\cite{tang} fitted a sampling density in high dimensions, whereas Visser et al.~\cite{visser} moved existing points along residual gradients. Each of these choices affects which regions of the domain enter the loss most often.

In a wave problem, the effect of a local residual on a receiver also depends on the time available for propagation. Daw et al.~\cite{daw} retained points where the training error persisted. Mao and Meng~\cite{mao} used residuals and gradients together to locate sharp features. When measurements are available, the neural tangent kernel can guide the joint selection of collocation and experimental points, as in Lau et al.~\cite{lau}. In the forward problems considered here we know the receiver locations and window shapes in advance. Their readings are unknown.

The sampling law and the weights in the loss play different roles. Self-adaptive weights change the penalty assigned to individual points \cite{mcclenny}, and joint weighting and sampling change both their frequency and their contribution \cite{chen}. For time-dependent equations, causal training gives priority to earlier residuals \cite{wangcausal}. Lin and Chen~\cite{lin} incorporated causality into adaptive sampling. Guo et al.~\cite{guo} likewise used temporal information to distribute collocation points. A terminal observation adds a spatial dependence to this choice. At the same instant, two receivers can be sensitive to residuals in different parts of the domain.

The dual-weighted residual (DWR) method of Becker and Rannacher~\cite{becker} relates the error in an output to residuals weighted by an adjoint. Chakraborty et al.~\cite{chakraborty} studied multigoal DWR estimation with PINNs. Roth et al.~\cite{roth} used a neural network to approximate the adjoint for a finite element solution. Recovery-based indicators have also been used to refine PINN collocation sets \cite{lu}. For the three receivers above, separate adjoints tell us where each reading is sensitive to the residual. They leave open how to sample a point that matters to only one receiver when every draw must serve all three.

For a fixed weighted sum of channel second moments, the vector importance-sampling rule gives a density proportional to the square root of a weighted sum of squares \cite{llorente}. A small aggregate can still leave one receiver with a large sampling error. We scale each channel by its prescribed tolerance and minimize the largest of the resulting second moments. The relative weights then follow from the allocation problem. We also reserve a fraction of the baseline probability at each point, since the reciprocal probabilities enter the training loss.

The main contributions of this work are as follows.
\begin{enumerate}
\item We derive a signed error identity for terminal averages of semilinear waves. It separates the leading residual integral from three corrections due to the nonlinear reaction, the interior adjoint defect and the terminal trace mismatch.
\item We derive a shared minimax allocation with a probability floor. A computable primal--dual gap measures the accuracy of the allocation, and a perturbation bound quantifies the effect of errors in the adjoint channels.
\item We distinguish sampling accuracy from prediction accuracy in two- and three-dimensional wave problems. Repeated draws from fixed pools quantify errors in the signed integrals. Paired training runs show how receiver and field errors depend on the sampling rule, goal penalty and computational budget.
\end{enumerate}

Section~\ref{sec:identity} derives the terminal error identity. Section~\ref{sec:proposal} develops the allocation rule, and Section~\ref{sec:method} describes its implementation in PINN training. Section~\ref{sec:bench} specifies the wave problems and reference solutions. Section~\ref{sec:results} examines sampling accuracy, prediction errors and computational cost. Section~\ref{sec:summary} summarizes the findings. Verification tests appear in \ref{sec:check}.

\section{Wave problem and terminal error identity}\label{sec:identity}
Let $\Omega=(0,1)^d$, $d\in\{1,2,3\}$, and write $s=t/T\in(0,1)$ for time scaled by the observation horizon $T$. We use unit physical wave speed. In normalized time the equation is
\begin{equation}\label{eq:wave}
 u_{ss}-T^2\Delta u+T^2G(u)=T^2 f(s,\bm x)
 \quad\text{in }Q=(0,1)\times\Omega .
\end{equation}
We evaluate $f(s,\bm x)$ at normalized time. All cases have homogeneous Dirichlet data and zero initial velocity. The driven wave starts from rest with zero displacement. For the manufactured waves we prescribe the initial displacement from the chosen modes. Define
\begin{equation}\label{eq:goal}
 J_i(w)=\int_\Omega\psi_i(\bm x) w(1,\bm x)\dd\bm x,\qquad
 E_i=J_i(u)-J_i(v).
\end{equation}
Each nonnegative window $\psi_i$ integrates to one. We prescribe a tolerance $\tau_i>0$ for each receiver before training. All receivers meet their tolerances precisely when $\max_i |E_i|/\tau_i\leq 1$.

For a trial field $v$ sharing the initial and boundary data, write
\begin{align}
 e&=u-v,& r&=v_{ss}-T^2\Delta v+T^2G(v)-T^2f,\\
 L_v&=\partial_{ss}-T^2\Delta+T^2G'(v),&
 R&=T^2\{G(u)-G(v)-G'(v)e\}.
\end{align}
Then $L_ve=-r-R$. The adjoint $z_i$ solves $L_vz_i=0$ with homogeneous spatial Dirichlet data and terminal data $z_i(1)=0$, $\partial_s z_i(1)=-\psi_i$. For a sufficiently regular reconstruction $\widetilde z_i$ satisfying the same spatial and terminal displacement traces, let
\begin{equation}
 d_i=L_v\widetilde z_i,\qquad b_i=\psi_i+\partial_s\widetilde z_i(1),\qquad
 \eta_i=-\int_Q r\widetilde z_i\dd Q .
\end{equation}
\begin{proposition}[Signed error identity]
For smooth fields with the stated traces,
\begin{equation}\label{eq:dwr}
 E_i=\eta_i-\int_Q R\widetilde z_i\dd Q-\int_Q e d_i\dd Q
             +\int_\Omega e(1)b_i\dd\bm x.
\end{equation}
\end{proposition}
\begin{proof}
Integrate $\widetilde z_i L_ve-eL_v\widetilde z_i$ on $Q$. Green's second identity eliminates spatial flux because both traces vanish. The matching Cauchy data eliminate the initial endpoint. At $s=1$ the surviving temporal term is $-e(1)\partial_s\widetilde z_i(1)$. Substitute $L_ve=-r-R$ and $-\partial_s\widetilde z_i(1)=\psi_i-b_i$ and rearrange.
\end{proof}
If $|G''|\le B$ between $u$ and $v$, Taylor's theorem gives $|R|\le T^2 B |e|^2/2$. This correction persists even with an exact adjoint. For the numerical allocation we need only the values of the adjoint at selected points. We interpolate these values multilinearly and use smooth polynomial fields to check the full identity \eqref{eq:dwr} in \ref{sec:check}.

Two details of the integration by parts matter for implementation. First, integration in $s$ puts the factors of $T^2$ in the residual of \eqref{eq:wave}. The terminal observation in \eqref{eq:goal} involves only a spatial integral. A prescribed physical velocity would enter as $u_s=T u_t$, which leaves the zero initial velocity unchanged. Second, the adjoint terminal velocity determines the sign of the trace correction.

Before imposing the trace conditions, Green's identity gives
\begin{align}
 \int_Q\bigl(\widetilde z_i L_ve-eL_v\widetilde z_i\bigr)\dd Q
 &=\left[\int_\Omega \bigl(\widetilde z_i e_s-e\widetilde z_{i,s}\bigr)
     \dd\bm x\right]_{s=0}^{s=1} \notag\\
 &\quad -T^2\int_0^1\!\int_{\partial\Omega}
 \bigl(\widetilde z_i\partial_{\bm n}e-e\partial_{\bm n}\widetilde z_i\bigr)
 \dd S\dd s .
 \label{eq:green}
\end{align}
The multiplication potential cancels pointwise on the left. The spatial term and the contribution at $s=0$ vanish under the stated constraints. If $\widetilde z_i(1)=0$ but its terminal velocity is approximate, the remaining term is $J_i(e)-\int_\Omega e(1)b_i\dd\bm x$. Thus the trace correction has a positive sign when moved to the right side of \eqref{eq:dwr}. This term would have been lost by substituting the exact terminal velocity before integration. The argument uses matching traces. With weakly imposed initial or boundary data, the corresponding terms of \eqref{eq:green} generally need to be retained.

When $G$ is twice continuously differentiable, its pointwise remainder can be written as
\begin{equation}
 R(s,\bm x)=T^2 e(s,\bm x)^2
 \int_0^1(1-\alpha)G''\bigl(v(s,\bm x)+\alpha e(s,\bm x)\bigr)\dd\alpha .
 \label{eq:taylor}
\end{equation}
For an exact adjoint only the nonlinear correction remains. If $G$ is linear as well, the leading integral gives the signed error exactly. With an approximate adjoint the corrections can cancel. Bounding the prediction error requires additional information about residuals and stability \cite{hillebrecht}. Stability estimates depend on the equation \cite{navier}, and verified residual bounds address the accuracy of the residual itself \cite{eiras}. Mishra and Molinaro~\cite{mishra} relate PINN generalization error to training error through stability and quadrature estimates. Our allocation analysis concerns the discrete integrals at a fixed network.

\section{Shared finite-pool proposal}\label{sec:proposal}
At a training refresh, fix the network and a pool $(y_j)_{j=1}^K\subset Q$. The reference probabilities $p_j>0$ sum to one. In our implementation $p_j=K^{-1}$. Form $a_{ij}=r(y_j)\widetilde z_i(y_j)/\tau_i$. The pool mean $\mu_i=\sum_j p_j a_{ij}$ approximates $-\eta_i/\tau_i$. Sampling $n$ independent indices from $q$ gives
\begin{equation}
 \widehat\mu_i=\frac1n\sum_{\ell=1}^n \frac{p_{j_\ell}a_{ij_\ell}}{q_{j_\ell}},
 \qquad \operatorname{Var}_q(\widehat\mu_i)=\frac{M_i(q)-\mu_i^2}{n},
 \qquad M_i(q)=\sum_j\frac{p_j^2 a_{ij}^2}{q_j}.
\end{equation}
The estimator is unbiased for the discrete integral under independent draws from the frozen proposal. The pool itself approximates a continuum integral. The joint design problem is
\begin{equation}\label{eq:minimax}
 V(A)=\min_{q\in\mathcal Q_\rho}\max_i M_i(q),\qquad
 \mathcal Q_\rho=\{q:\textstyle\sum_jq_j=1,\ q_j\ge\rho p_j\},\quad 0<\rho<1 .
\end{equation}
The floor gives $p_j/q_j\le 1/\rho$. For a batch of $n$ draws, the objective divided by $n$ bounds every receiver variance, even though using the same indices correlates the estimates. To minimize the largest variance itself one must subtract $\mu_i^2$ inside the maximum.

There is a useful connection with transductive experimental design \cite{fiez}. Take the candidate design vectors to be the coordinate vectors and the $i$th prediction vector to have entries $p_j a_{ij}$. The information matrix is then $\operatorname{diag}(q)$, and the inverse-information quadratic form for that prediction is exactly $M_i(q)$. Here the prediction vectors depend on the current wave field and its adjoints, and we constrain every candidate probability from below.

\begin{proposition}[Dual allocation and gap]\label{prop:dual}
Let $\Lambda_m=\{\lambda\in\R^m:\lambda_i\ge0,\sum_i\lambda_i=1\}$ and $s_j(\lambda)=\big(\sum_i\lambda_i a_{ij}^2\big)^{1/2}$. Then
\begin{align}
 V(A)&=\max_{\lambda\in\Lambda_m}D(\lambda),
 &D(\lambda)&=\min_{q\in\mathcal Q_\rho}\sum_i\lambda_i M_i(q),\\
 q_j(\lambda)&=\max\{\rho p_j,c p_js_j(\lambda)\},
 &\sum_jq_j(\lambda)&=1
 \label{eq:allocation}
\end{align}
when at least one $s_j$ is positive. If all $s_j$ vanish, any feasible proposal minimizes the inner problem. For each trial $\lambda$, $D(\lambda)$ and $\max_i M_i(q(\lambda))$ bracket $V(A)$.
\end{proposition}
\begin{proof}
Use an epigraph variable $t_0$ for the maximum in \eqref{eq:minimax}. The inequalities $M_i(q)\le t_0$ have a strictly feasible point with $q=p$ and $t_0>\max_i M_i(p)$. Slater's condition allows dualization \cite{boyd}. Stationarity in $t_0$ imposes $\lambda\in\Lambda_m$. The inner objective is $\sum_j p_j^2s_j^2/q_j$. For a positive score above the floor, stationarity gives $q_j=cp_js_j$. The complementary slackness condition clips the remaining coordinates at the floor. The total clipped mass begins at $\rho$ and is strictly increasing after the first positive coordinate leaves the floor. This determines $c$ uniquely. A zero score can stay at the floor because directing its excess mass to a positive score reduces the objective. Dual feasibility gives the lower bound and primal feasibility gives the upper bound.
\end{proof}

For a uniform base law and fixed $\lambda$, the inner minimization reduces to the bounded importance-sampling problem of El Hanchi and Stephens~\cite{elhanchi}, with lower bound $\rho/K$ and scores $p_js_j$. We sort the scores to find the normalization constant. The outer problem chooses $\lambda$ for the competing receivers.

Where the inner minimizer is unique, the envelope theorem gives $\nabla D(\lambda)=(M_i(q(\lambda)))_i$. At a tie, any inner minimizer supplies a supergradient through the same formula. We use this vector in a simplex-constrained SLSQP solve and also evaluate the uniform multiplier and the vertices. We divide the primal--dual gap by the attained maximum moment and report zero when all channels vanish. At an optimal pair every receiver with positive multiplier attains the largest moment.

\begin{proposition}[Perturbation of adjoint channels]\label{prop:stab}
Define $W(A,q)=\max_i \sqrt{M_i(q)}$ and $\delta=\max_i(\sum_jp_j(a_{ij}-\widetilde a_{ij})^2)^{1/2}$ on the same pool. If $\widetilde q$ is $\varepsilon$-optimal for $W(\widetilde A,\cdot)$ and $q^*$ minimizes $W(A,\cdot)$, then
\begin{equation}\label{eq:stability}
 W(A,\widetilde q)-W(A,q^*)\le 2\rho^{-1/2}\delta+\varepsilon .
\end{equation}
\end{proposition}
\begin{proof}
The reverse triangle inequality for each channel in the norm with squared weights $p_j^2/q_j$ gives a difference of at most $\rho^{-1/2}\delta$, since $p_j^2/q_j\le p_j/\rho$. The maximum preserves the bound. Apply it at both proposals and use $\varepsilon$-optimality on $\widetilde A$.
\end{proof}
The units of $\varepsilon$ are those of $W$. For the numerically computed dual pair it can be bounded by $\sqrt{\max_i M_i(q)}-\sqrt{D(\lambda)}$. Comparing adjoint resolutions supplies a numerical perturbation on the pool. Certification relative to the exact adjoint would require a bound for the remaining adjoint discretization error.

\subsection{Competing receivers and the probability floor}
A two-point pool illustrates how the minimax rule responds to competing receivers. Take $p_1=p_2=1/2$, channel rows $(1,0)$ and $(0,2)$, and $\rho=0.1$. With $q_1=t$ the normalized channel second moments are
\begin{equation}
 M_1(t)=\frac{1}{4t},\qquad
 M_2(t)=\frac{1}{1-t},\qquad 0.05\le t\le0.95.
\end{equation}

The decreasing $M_1$ and increasing $M_2$ intersect at $t=0.2$, giving a worst moment of $1.25$. Uniform sampling gives $2$ and allocation by mean absolute score gives $1.5$. Optimizing for receiver 1 alone gives $t=0.95$ and raises $M_2$ to $20$.

The example also distinguishes second moments from sampling variances. The squared means of the two channels are $1/4$ and $1$, respectively. Equalizing $M_1$ and $M_2$ leaves their centered moments unequal. For an arbitrary pool and a feasible proposal, write $B(q)=\max_i[M_i(q)-\mu_i^2]$ and $S(q)=\max_i M_i(q)$. Since $\mu_i^2$ is nonnegative and independent of the proposal,
\begin{equation}
 S(q)-\max_i \mu_i^2\;\le\; B(q)\;\le\;S(q).
 \label{eq:centered}
\end{equation}
Thus $S(q)/n$ bounds the variance of each sample mean. A large channel mean can make this bound loose. Both criteria concern random draws from the pool and leave the quadrature error of the pool itself unaccounted for.

For a trial multiplier $\lambda$, define $s_j$ as in Proposition~\ref{prop:dual}. For the implemented uniform base law, sort these scores as $s_{(1)}\le\cdots\le s_{(K)}$. If the first $\ell$ entries lie at the floor and the remaining entries have positive sum, the unit-mass equation gives
\begin{equation}
 c_\ell=\frac{K-\ell\rho}{\sum_{j=\ell+1}^{K}s_{(j)}} .
 \label{eq:sorted}
\end{equation}
The implemented routine scans the positive suffix sums in order of $\ell$ and takes the first index satisfying $c_\ell s_{(\ell+1)}\ge\rho$. The test must succeed by the time only the largest score remains, since its assigned mass then exceeds the floor. To see the lower side of the breakpoint at the first feasible index $\ell>0$, the previous trial constant satisfied $c_{\ell-1}s_{(\ell)}<\rho$. Removing that coordinate from the proportional allocation and assigning it the floor reduces the mass available to the remaining scores. The new constant $c_\ell$ is smaller than $c_{\ell-1}$, so the removed coordinate stays below the floor. Ties at the threshold produce the same proposal. The all-zero case is handled directly by returning the base distribution. The construction requires a sort and a pass over the suffix sums.

Raising $\rho$ reduces the largest possible importance weight and the coefficient in \eqref{eq:stability}. It also restricts the feasible set, so $V(A)$ can only increase or stay constant. We use the same floor for all methods.

\subsection{Comparison with worst centered variance}\label{sec:variance_comparison}
Let $C_i(q)=M_i(q)-\mu_i^2$ denote the variance of one importance-weighted draw for receiver $i$. When $\mu_i$ is available from a scored finite pool, a different design criterion is $\min_q\max_i C_i(q)$. Its epigraph problem satisfies the same Slater condition as \eqref{eq:minimax}. Its dual function is
\begin{equation}
 D_{\mathrm{var}}(\lambda)=D(\lambda)-\sum_i\lambda_i\mu_i^2,
 \qquad
 \partial^+ D_{\mathrm{var}}(\lambda)\ni
 \bigl(M_i(q(\lambda))-\mu_i^2\bigr)_{i=1}^m .
 \label{eq:variance_dual}
\end{equation}
Since the offset is independent of $q$, centering changes only the outer maximization. We use the centered solver in the fixed-pool tests. A second control, Equal RMS, fixes $\lambda_i=1/m$ in \eqref{eq:allocation}. It uses the same squared scores and probability floor as Minimax, so comparing the two measures the effect of optimizing the receiver weights.

The uncentered bound controls $M_i/n$ for all receivers without placing weight on a favorable cancellation in the estimated mean. If $q_S$ and $q_C$ are the exact minimizers of $\max_i M_i$ and $\max_i C_i$, respectively, \eqref{eq:centered} gives
\begin{equation}
 0\le \max_i C_i(q_S)-\max_i C_i(q_C)\le \max_i\mu_i^2.
 \label{eq:variance_gap}
\end{equation}
For an approximate $q_S$, its absolute gap for the second-moment problem can be added to the right-hand side. The bound follows by comparing each centered maximum with the uncentered maximum at the same proposal. It can be informative when signed cancellation makes all means small. Where those means are appreciable, the centered optimization can improve the worst conditional variance. Neither objective directly minimizes a joint quantile of $\max_i |\widehat\mu_i-\mu_i|$, which depends on the joint distribution of the channels. The repeated-draw study in Section~\ref{sec:repeat} measures that quantile separately.

\section{Implementation and comparison protocol}\label{sec:method}
\subsection{Trial field, loss and adjoint discretization}
The trial field is
\begin{equation}\label{eq:lift}
 v_\theta(s,\bm x)=u_0(\bm x)+s^2\prod_{k=1}^{d}4x_k(1-x_k)\,
 N_\theta(2s-1,2\bm x-\bm 1).
\end{equation}
The factor $s^2$ enforces zero initial velocity. Since $u_0$ vanishes on the faces, the spatial product enforces the Dirichlet data exactly \cite{berrone}. In every dimension we use four fully connected hidden layers of width 36 with tanh activations, Xavier normal weights and zero biases. Automatic differentiation gives the residual in \eqref{eq:wave}.

We keep this architecture fixed across sampling rules. Sparse networks \cite{spinn} would change the trial space, while separable networks \cite{separable} would change the cost of differentiation. Hybrid relaxation methods also alter the work per update by coupling a neural operator with a numerical solver \cite{hybrid}.

The residual loss can be ill-conditioned \cite{rathore}. For hyperbolic equations, stability and approximation errors also affect the relation between the residual and the field error \cite{qian}. Since both conditioning \cite{cao} and gradient alignment \cite{align} influence progress during optimization, we report the number of loss evaluations, including line searches, alongside the number of updates.

At each refresh, retain $N$ fixed points and draw $M$ mobile indices with replacement from the new candidate pool. During both optimizer stages, keep their coordinates and importance weights fixed. The loss for the unpenalized methods is
\begin{equation}\label{eq:loss}
 \mathcal L(\theta)=\frac{1}{N+M}
 \left[\sum_{y\in F}r_\theta(y)^2+
       \sum_{\ell=1}^{M}\frac{p_{j_\ell}}{q_{j_\ell}}r_\theta(y_{j_\ell})^2\right].
\end{equation}
At fixed $\theta$ the mobile sum has conditional expectation $M\sum_j p_jr_\theta(y_j)^2$. Differentiation introduces a different integrand, $\nabla_\theta r_\theta^2$. Its importance-weighted covariance depends on the parameter derivatives of the network, which do not enter the scores $a_{ij}$. A smaller DWR second moment can therefore coexist with a larger gradient variance.

Starting in round two, the penalized runs add the term
\begin{equation}\label{eq:penalty}
 \frac{\gamma}{m}\sum_{i=1}^m
 \left(\frac{1}{N_q}\sum_{k=1}^{N_q}
 \frac{\widetilde z_i(\xi_k) r_\theta(\xi_k)}{\tau_i}\right)^2 ,
 \qquad \gamma=5\times10^{-4}.
\end{equation}
The same independent scrambled Sobol rule $(\xi_k)$ is fixed across rounds for a seed. Its adjoint weights come from the preceding round and are held fixed during both optimizers. This penalty requires no exact observation or pointwise reference field.

Equation~\eqref{eq:penalty} squares the signed sum for each receiver. Contributions from two points can therefore cancel. Pointwise loss attention \cite{song} and residual-based attention \cite{rba} act locally. A variational treatment of residual weighting is given in \cite{toscano}.

The centered finite-difference march uses $n_a$ nodes along each spatial axis, spatial spacing $h=(n_a-1)^{-1}$, and time spacing $k=h/2$ in $s$. Set the final grid function to zero and the penultimate one to $k\psi_i$. For a smooth adjoint, the differential equation and zero final displacement give $z_{i,ss}(1)=0$, so this initialization has a local value error of order $k^3$. The subsequent updates use the $2d+1$ point Laplacian and the frozen potential $T^2G'(v)$. We check
\begin{equation}
 4dT^2(k/h)^2+k^2\max\{0,\max_{Q_h} T^2 G'(v)\}<4 .
\end{equation}
This test checks the upper end of the instantaneous discrete spectrum. A negative potential can still lead to growth, and the test alone gives no long-time stability guarantee for varying potentials. We interpolate the adjoint multilinearly at candidate and quadrature points. The forward reference uses a separate grid.

\subsection{Adjoint-guided minimax collocation and baseline methods}\label{sec:algorithm}
\begin{table}[t]
\centering
\caption{Primary training protocol. $n_a$ is the number of nodes per spatial axis for each adjoint.}
\label{tab:protocol}
\begin{tabular}{ll}
\toprule
Setting & Value\\
\midrule
Seeds & 1234, 2025, 3141, 2026, 4111\\
Training rounds & 4\\
Fixed, mobile, candidate counts & $768,384,8192$\\
Adam updates per round & 160, step size $10^{-3}$\\
L-BFGS per round & $\le28$ inner iterations, strong Wolfe line search\\
Adjoint grid and sensor count & $n_a=21$, $m=3$\\
Probability floor and goal scale & $\rho=0.1$, $\tau_i=10^{-2}$\\
Supplementary penalty rule & $N_q=512$, $\gamma=5\times10^{-4}$\\
Arithmetic & CPU, double precision, one PyTorch thread per run\\
\bottomrule
\end{tabular}
\end{table}

Within each benchmark and seed the six methods share the initialization, fixed points and candidate pools. All sample uniformly in round one. Later rounds use uniform sampling, residual-magnitude importance sampling (RAM--IS), Equal DWR or Minimax. We also run RAM--IS and Minimax with the penalty in \eqref{eq:penalty}. Each round starts with fresh optimizer states. Adam \cite{kingma} precedes L-BFGS \cite{liu}. We record both the internal L-BFGS iterations and the number of loss evaluations.

Algorithm~\ref{alg:allocation} scales a nonzero channel matrix by its largest absolute entry. This leaves the probabilities and relative gap invariant. Multiplying the bounds by the square of that entry restores the original units. We maximize the dual by sequential least squares programming (SLSQP) and compare the returned multiplier with the uniform multiplier and each simplex vertex. We retain the candidate with the largest dual lower bound and compute its primal--dual gap independently.

\begin{algorithm}[tbp]
\caption{Probability-floor minimax allocation on a uniform candidate pool}
\label{alg:allocation}
\begin{algorithmic}[1]
\Require Signed channels $A=(a_{ij})\in\mathbb R^{m\times K}$, floor $\rho$
\Ensure Proposal $q$, multiplier $\lambda$, relative primal--dual gap $g$
\State $\alpha\gets\max_{i,j}|a_{ij}|$, \quad $p\gets\bm 1/K$, \quad $u\gets\bm 1/m$
\If{$\alpha=0$}
  \State \Return $(p,u,0)$
\EndIf
\State $B\gets A/\alpha$
\Function{EvaluateDual}{$\lambda$}
  \State $s_j\gets(\sum_i\lambda_i b_{ij}^2)^{1/2}$ for each candidate $j$
  \If{all scores vanish}
    \State $q\gets p$
  \Else
    \State Sort scores and find $c$ by \eqref{eq:sorted}
    \State $q_j\gets\max\{\rho/K,c s_j/K\}$ and normalize to unit mass
  \EndIf
  \State $M_i\gets\sum_j b_{ij}^2/(K^2q_j)$ for every receiver $i$
  \State \Return $(q,\bm M,\lambda^\top\bm M)$
\EndFunction
\State Search $\Lambda_m$ from $u$ using the dual value and supergradient $\bm M$
\State Clip and normalize the returned multiplier to obtain $\lambda^{\mathrm{trial}}$
\State Evaluate $\lambda^{\mathrm{trial}}$, $u$ and all simplex vertices
\State Select $(\lambda,q,\bm M,D)$ with the largest tested dual value $D$
\State $g\gets\max\{0,\max_i M_i-D\}/\max_i M_i$
\State \Return $(q,\lambda,g)$
\end{algorithmic}
\end{algorithm}

Each round of Algorithm~\ref{alg:training} uses two states of the network. The field at the start of the round fixes the potential, the sampling probabilities and the adjoint coefficients in the penalty. At each optimizer step we recompute the residual at the current parameters, including at the penalty quadrature points. Backpropagation thus passes through the residual alone. The next round inherits the fitted parameters and starts with fresh Adam and L-BFGS states.

\begin{algorithm}[tbp]
\caption{Adjoint-Guided Minimax Collocation for a semilinear wave PINN}
\label{alg:training}
\begin{algorithmic}[1]
\Require Wave and sensor data, seed, $N,M,K$, round count, floor $\rho$
\Require Adjoint grid, optimizer budgets, optional goal coefficient $\gamma$
\Ensure Trained field and round-level allocation, accuracy and work logs
\State Initialize $v_\theta$ by \eqref{eq:lift} and draw $N$ fixed points
\State Generate a seed-specific quadrature set if the goal penalty is requested
\For{each training round $k$}
  \State Draw a fresh pool of $K$ candidates and set $p_j\gets 1/K$
  \If{$k=1$}
    \State Use $q\gets p$ and disable the goal penalty
  \Else
    \State Freeze the starting field and march each terminal adjoint backward
    \State Score the pool with $a_{ij}\gets r(y_j)\widetilde z_i(y_j)/\tau_i$
    \State $(q,\lambda,g)\gets$ Algorithm~\ref{alg:allocation}$(A,\rho)$
    \State Enable \eqref{eq:penalty} if requested, with frozen adjoint coefficients
  \EndIf
  \State Draw $M$ indices with replacement from $q$
  \State Fix mobile weights $p_j/q_j$ and assign unit weights to the fixed points
  \State Apply Adam, then full-batch L-BFGS, to \eqref{eq:loss} with any enabled penalty
  \State Record terminal and field errors, residual counts and allocation diagnostics
\EndFor
\State \Return fitted field and recorded quantities
\end{algorithmic}
\end{algorithm}

The uniform baseline uses $q=p$ in every round. The equal-RMS and centered-variance controls use the constructions of Section~\ref{sec:variance_comparison}. RAM--IS uses the clipped scores $|r(y_j)|$ and requires adjoints only when its goal penalty is enabled. Equal DWR uses the clipped arithmetic mean $m^{-1}\sum_i|a_{ij}|$. Every method with a nonuniform proposal applies $p_j/q_j$ to the sampled squared residual. These substitutions specify the baseline proposal stages without otherwise changing the loss or training protocol.

One adjoint history occupies $n_a^d(2n_a-1)$ grid values. All $m$ receivers share one evaluation of the potential. For fixed dimension the work for the backward marches and the storage for interpolation both scale linearly with the total number of adjoint grid values. Once interpolation is complete, forming the channels takes $Km$ products. Each dual evaluation costs $O(Km)$ for the weighted sums and moments and $O(K\log K)$ for sorting. Total work also depends on the number of dual evaluations and the cost of differentiating the network.

The residual counter uses the actual number of loss closures, including L-BFGS line-search evaluations. To make its definition explicit, let $c_b$ be the number of Adam and L-BFGS evaluations at round $b$, let $I_b$ indicate whether adaptive candidate scores are computed, and let $P_b$ indicate whether the goal penalty is active. Then the cumulative number of counted residual point evaluations is
\begin{equation}
 C_k=\sum_{b=1}^{k} \left[I_b K+c_b\bigl(N+M+P_b N_q\bigr)\right].
 \label{eq:counter}
\end{equation}
In the initial uniform round $I_1=P_1=0$. Uniform sampling has $I_b=0$ throughout. Reusing a batch during a line search incurs another residual evaluation at every point. The counter omits validation and adjoint operations. Since the primary runs shared the machine, we use a separate serial experiment to compare elapsed times.

\subsection{Paired runs and serial timing}\label{sec:revision_design}
For the driven 3D wave we compare four proposals under the same penalty. RAM--IS scores the residual alone. Equal DWR uses the mean absolute channel score, and Equal RMS uses $s_j=(m^{-1}\sum_i a_{ij}^2)^{1/2}$. Minimax optimizes the weights in that square root. We match the five seeds, candidate pools, quadrature rule, optimizer schedule, floor and penalty coefficient. All four runs at a given seed start from the same first-round field. After the first refresh, the adjoints in the penalty can differ because each run has its own fitted field. For the first three seeds we repeat Minimax with $\gamma=2.5\times10^{-4}$ and $10^{-3}$, bracketing the baseline $5\times10^{-4}$.

We ran these 20 matched trajectories serially on an Intel Core i9-14900HX CPU in double precision with one PyTorch thread. We randomized the order reproducibly within each seed. Timing began with the first candidate pool after a separate warm-up. It covered scoring, evaluation of the potential, adjoint marching, interpolator construction, interpolation, allocation and optimization. We timed the two forward passes for the PDE loss and goal quadrature separately and their common backward pass once. Initialization, reference construction, validation and file writes were outside the timed interval.

We evaluated the network at initialization, after every 40 Adam updates and at the end of each L-BFGS stage. For each seed the shortest of the four total training times sets the common time limit. We use the last checkpoint reached within that limit and record the unused time. The curves follow the same convention at each time or point budget, so every plotted error comes from an observed network state.

\section{Multidimensional benchmarks}\label{sec:bench}
All multidimensional runs use $T=0.75$ in the unit box. Let $\beta(z)=(1-z^2)_+^4$. The sensor at center $\bm c_i$ is
\begin{equation}
 \psi_i(\bm x)=\prod_{k=1}^d \frac{\beta((x_k-c_{ik})/0.22)}{0.22(256/315)}.
\end{equation}
The supports lie strictly inside the domain. The three centers are $(0.24,0.31)$, $(0.74,0.33)$ and $(0.49,0.74)$ in 2D, and $(0.24,0.30,0.32)$, $(0.74,0.35,0.64)$ and $(0.49,0.73,0.39)$ in 3D.

\subsection{Manufactured Klein--Gordon waves in 2D and 3D}
For $G(u)=u^3$, set $\Phi_{\bm k}(\bm x)=\prod_{j=1}^d \sin(\pi k_j x_j)$,
$\bm k=(1,\ldots,1)$, and $\bm l=(2,2)$ in 2D or $(2,1,2)$ in 3D. The reference field is
\begin{equation}\label{eq:exact}
 u(s,\bm x)= (0.18+0.60s^2)\Phi_{\bm k}(\bm x)
             +0.27s^2\cos(\pi s)\Phi_{\bm l}(\bm x).
\end{equation}
Substitution in \eqref{eq:wave} gives the forcing through $\Delta\Phi_{\bm k}=-\pi^2\|\bm k\|_2^2\Phi_{\bm k}$. The higher mode vanishes initially and changes the spatial pattern as the wave evolves. The cubic reaction couples the two modes. Training uses the prescribed initial displacement and forcing, with no interior values of the exact solution.

\subsection{Three-dimensional forced \texorpdfstring{$\phi^4$}{phi-four} wave}
\begin{figure}[t]
\centering\includegraphics[width=.95\linewidth]{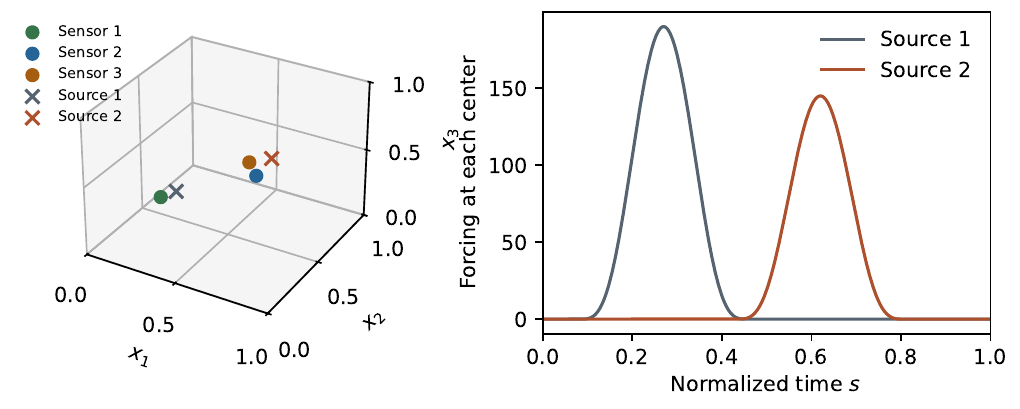}
\caption{3D driven-wave benchmark. Spatial locations of the centers of the three receivers and two sources (left), and the two source amplitudes as functions of normalized time at their spatial centers (right).}
\label{fig:geometry}
\end{figure}

Use $G(u)=4(u^3-u)$ and zero initial data. Two interior pulses drive the field,
\begin{equation}\label{eq:force}
 f(s,\bm x)=\sum_{j=1}^{2} A_j\,
 \beta\big((s-s_j)/0.19\big)
 \prod_{k=1}^3\beta\big((x_k-b_{jk})/0.24\big).
\end{equation}
The two pulses have amplitudes $A=(190,145)$ and peak at $(s_1,s_2)=(0.27,0.62)$. Their spatial centers are $(0.31,0.33,0.37)$ and $(0.68,0.61,0.57)$ (Fig.~\ref{fig:geometry}). We compute the forward solution with a centered second-order scheme on grids of 25, 41 and 65 nodes per axis, using $k=h/2$. The forcing vanishes near $s=0$, so both starting levels are zero. We use the 65-node solution as the reference except in the refinement tests.

\subsection{Reference construction and error metrics}\label{sec:metrics}
The source in the manufactured case can be recovered explicitly from the two prescribed modes. For a mode $\Phi_{\bm k}$ with time coefficient $a(s)$, its linear contribution to $f$ is
\begin{equation}
 \left[T^{-2}a''(s)+\pi^2\norm{\bm k}_2^2a(s)\right]\Phi_{\bm k}(\bm x).
\end{equation}
Adding the two modal contributions and $G(u)$ gives the prescribed forcing. The two coefficients have zero initial derivative, and $u(0,\bm x)=0.18\Phi_{\bm k}(\bm x)$.

For the driven reference denote the field at time $s_b=bk$ on the reference mesh by $U^b$. At an interior grid node the update is
\begin{equation}
 U^{b+1}=2U^b-U^{b-1}+(kT)^2\bigl(\Delta_h U^b+f(s_b,\cdot)-G(U^b)\bigr),
 \label{eq:referenceupdate}
\end{equation}
with zero values on the boundary. We interpolate linearly in time and multilinearly in space at the common evaluation points. The refinement differences in Table~\ref{tab:ref} include both time stepping and interpolation. Only the evaluation and diagnostic routines use the reference fields.

The common space--time evaluation set $\mathcal Y_{\mathrm{ev}}$ contains $8192$ held-out scrambled Sobol points. With the appropriate reference $u_{\rm ref}$, the reported field metric is
\begin{equation}
 E_{\rm field}=\left(
 \frac{\sum_{y\in\mathcal Y_{\mathrm{ev}}}|u_{\rm ref}(y)-v(y)|^2}
 {\sum_{y\in\mathcal Y_{\mathrm{ev}}}|u_{\rm ref}(y)|^2}
 \right)^{1/2}.
 \label{eq:fieldmetric}
\end{equation}
We integrate each terminal observation by a tensor Gauss--Legendre rule with 12 nodes per coordinate on its support. The weights include the receiver profile and change of variables. We report $E_{\max}=\max_i |E_i|/\tau_i$ and $E_{\rm field}$ separately. The former measures the largest departure in tolerance units, while the latter covers the entire space--time domain. We use sample medians and linearly interpolated quartiles across matched seeds.

\section{Computational experiments}\label{sec:results}
\subsection{Sampling accuracy on fixed candidate pools}\label{sec:repeat}
\begin{table}[htbp]
\centering
\small
\caption{Forced-wave reference changes evaluated at identical space--time and observation nodes. The field column divides the difference norm by the finer-grid norm. Sensor differences are signed coarse minus fine.}
\label{tab:ref}
\begin{tabular}{lrrrr}
\toprule
Grid pair & Relative field change & $\Delta J_1$ & $\Delta J_2$ & $\Delta J_3$\\
\midrule
25--41 & 0.0167 & 0.00302 & -0.000134 & 0.000929\\
41--65 & 0.00585 & 0.00143 & -2.02e-05 & -6.69e-05\\
\bottomrule
\end{tabular}
\end{table}

Refining the driven-wave grid from 41 to 65 nodes per axis changes the space--time field by \RefField\% in relative $L^2$ (Table~\ref{tab:ref}). The largest shift in a receiver average is \RefGoal{} tolerance units. We return to the finer 81-node calculation below, where the difference between two sampling rules is smaller than this shift.

\begin{table}[htbp]
\centering
\small
\caption{Median ratio of the worst second moment to that of uniform sampling. Each median uses five frozen networks and one pool per network.}
\label{tab:audit}
\begin{tabular}{lrrrrrr}
\toprule
Benchmark & RAM--IS & Equal DWR & Minimax & Sensor 1 & Sensor 2 & Sensor 3\\
\midrule
2D manufactured KG & 0.581 & 0.336 & 0.293 & 4.944 & 6.028 & 6.525\\
3D manufactured KG & 0.533 & 0.184 & 0.157 & 7.534 & 7.306 & 6.345\\
3D driven $\phi^4$ & 0.072 & 0.038 & 0.033 & 4.038 & 0.789 & 1.478\\
\bottomrule
\end{tabular}
\end{table}

\begin{figure}[htbp]
\centering\includegraphics[width=\linewidth]{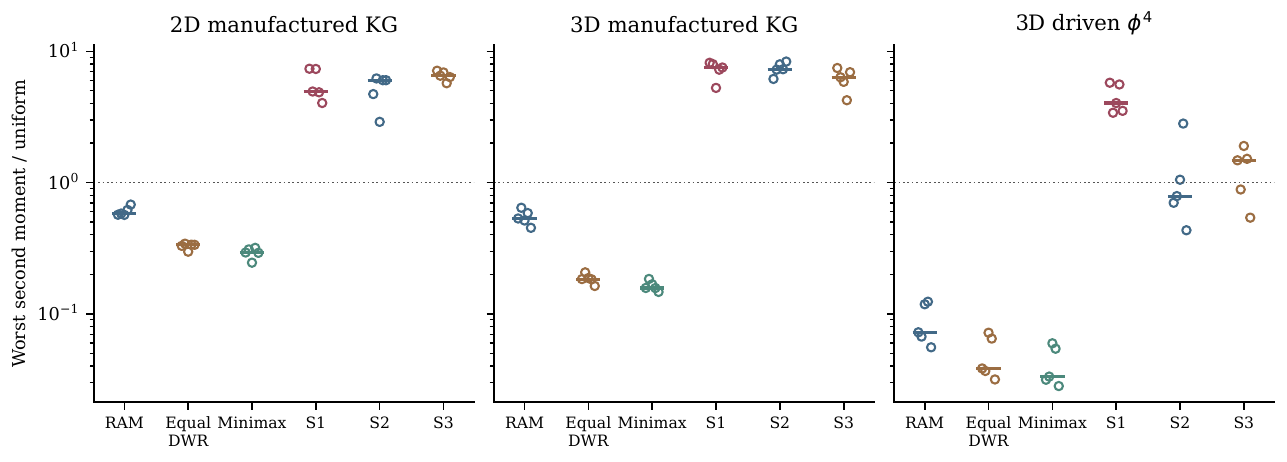}
\caption{Finite-pool allocation tests. Open markers show individual checkpoints and short bars show their medians. The ordinate is the maximum of the three channel second moments divided by the maximum obtained with uniform sampling on the same pool. S1--S3 denote proposals optimized for a single sensor. The equal-RMS and centered-variance controls are reported separately in Table~\ref{tab:criteria}.}
\label{fig:allocation}
\end{figure}

For each benchmark we froze the five final Minimax networks and scored 8192 fresh scrambled Sobol points with 29 adjoint nodes per axis. We summed the moments directly over the same pool for every proposal. Table~\ref{tab:audit} and Fig.~\ref{fig:allocation} show the cost of optimizing for just one receiver. All three multipliers exceeded 0.01 on every one of the \AuditCount{} pools. The largest relative primal--dual gap was \MaxGap{} in this test and \TrainGap{} during adaptive training.

We next computed the probabilities with 13 adjoint nodes per axis and evaluated them on the 29-node channels. The median excess in $W$ was \ExcessMedian{}, well below the median bound of \BoundMedian{} from \eqref{eq:stability}. The bound allows the largest channel discrepancy to coincide with the largest admissible importance weight. The comparison uses the finer numerical adjoint as its reference, so it measures sensitivity to grid resolution.

\begin{table}[htbp]
\centering
\small
\caption{Worst second moment and worst centered moment, each relative to uniform on the same frozen pool. Entries give median second-moment ratio / median centered-moment ratio across five final Minimax checkpoints.}
\label{tab:criteria}
\begin{tabular}{lrrrr}
\toprule
Case & Equal DWR & Equal RMS & Minimax & Variance minimax \\
\midrule
2D manufactured KG & 0.336 / 0.334 & 0.316 / 0.315 & 0.293 / 0.295 & 0.299 / 0.291 \\
3D manufactured KG & 0.184 / 0.183 & 0.175 / 0.175 & 0.157 / 0.158 & 0.160 / 0.157 \\
3D driven $\phi^4$ & 0.038 / 0.038 & 0.036 / 0.036 & 0.033 / 0.033 & 0.034 / 0.033 \\
\bottomrule
\end{tabular}
\end{table}

Table~\ref{tab:criteria} pairs each second moment with its centered counterpart. We compute both by summing over the same candidates and divide each by the corresponding maximum under uniform sampling. The centered allocation uses the channel means from this pool, so it requires no observations of the exact solution.

\begin{table}[htbp]
\centering
\small
\setlength{\tabcolsep}{3.5pt}
\caption{Frozen 3D driven-wave results with 4,096 repetitions of 384 draws per proposal and checkpoint. Each row reports medians across five seeds. $S$ and $V$ are the worst second and centered moments relative to uniform. The last column gives the 50th and 90th percentiles of the maximum absolute error across receivers, against the full pool mean.}
\label{tab:repeat}
\begin{tabular}{llrrrrrr}
\toprule
State & Proposal & $S$ & $V$ & $\mathrm{RMSE}_1$ & $\mathrm{RMSE}_2$ & $\mathrm{RMSE}_3$ & $Q_{.50}$ / $Q_{.90}$ \\
\midrule
Common round 1 & Uniform & 1.000 & 1.000 & 14.3 & 15.2 & 13.6 & 14.6 / 29.6 \\
 & RAM--IS & 0.046 & 0.045 & 3.12 & 3.38 & 3.13 & 3.99 / 6.67 \\
 & Equal DWR & 0.029 & 0.028 & 2.28 & 2.68 & 2.61 & 3.13 / 5.31 \\
 & Equal RMS & 0.027 & 0.026 & 2.33 & 2.59 & 2.53 & 3.03 / 5.19 \\
 & Minimax & 0.025 & 0.024 & 2.47 & 2.51 & 2.52 & 3.13 / 5.27 \\
 & Variance minimax & 0.026 & 0.024 & 2.53 & 2.46 & 2.46 & 3.07 / 5.2 \\
RAM--IS + goal final & Uniform & 1.000 & 1.000 & 11.7 & 15.7 & 13.6 & 15.1 / 30.6 \\
 & RAM--IS & 0.078 & 0.077 & 3.41 & 4.1 & 4.1 & 4.85 / 8.19 \\
 & Equal DWR & 0.043 & 0.043 & 2.58 & 3.14 & 3.13 & 3.67 / 6.25 \\
 & Equal RMS & 0.039 & 0.039 & 2.61 & 3.07 & 3.04 & 3.63 / 6.12 \\
 & Minimax & 0.035 & 0.035 & 3 & 2.99 & 3 & 3.68 / 6.29 \\
 & Variance minimax & 0.036 & 0.035 & 3.01 & 2.98 & 3.01 & 3.71 / 6.26 \\
Minimax final & Uniform & 1.000 & 1.000 & 11.4 & 12.7 & 11.8 & 13.3 / 24.5 \\
 & RAM--IS & 0.072 & 0.072 & 3.35 & 4.24 & 3.9 & 4.66 / 8.01 \\
 & Equal DWR & 0.038 & 0.038 & 2.56 & 3.13 & 2.93 & 3.51 / 5.98 \\
 & Equal RMS & 0.036 & 0.036 & 2.58 & 3.08 & 2.87 & 3.46 / 5.95 \\
 & Minimax & 0.033 & 0.033 & 2.85 & 2.84 & 2.84 & 3.6 / 5.93 \\
 & Variance minimax & 0.034 & 0.033 & 2.82 & 2.84 & 2.86 & 3.55 / 5.95 \\
\bottomrule
\end{tabular}
\end{table}

For the driven wave we also test how the source of the network affects the comparison. At each seed we take the common first-round network and the final RAM--IS + goal and Minimax networks. We use the same 8192 coordinates and 29-node grid for all three. On each pool we draw 4096 batches of $M=384$ points per proposal. Each batch estimates all three signed means, and the proposals share the underlying uniform random numbers. We subtract the corresponding full-pool means to obtain the sampling errors in Table~\ref{tab:repeat}.

For an individual channel the root mean square error is $\sqrt{C_i(q)/M}$. To quantify the probability of a large error at any receiver we also estimate the 90th percentile of $\max_i|\widehat\mu_i-\mu_i|$ directly from the batches.
For each pool we divided this percentile by its uniform counterpart and then took the median across seeds. The Minimax ratios were 0.183 after the common first round, 0.203 for the final RAM--IS + goal networks and 0.197 for the final Minimax networks. Relative to Equal RMS the corresponding ratios were 1.015, 1.011 and 0.998. The improvement over uniform sampling persisted across all three sources of networks, but neither square-root rule consistently gave the smaller tail error.

On the driven-wave pools, optimizing the centered criterion reduced the worst variance by a median of 1.01\% relative to Minimax. The largest reduction was 5.56\%. The largest increase was 0.11\%, within the scale of the numerical gaps. The largest relative gap for the centered problem was 0.00931. Across receivers, the median absolute relative difference between empirical and theoretical root mean square errors was 0.77\%.

\subsection{Receiver and field errors after four rounds}
\begin{figure}[htbp]
\centering\includegraphics[width=\linewidth]{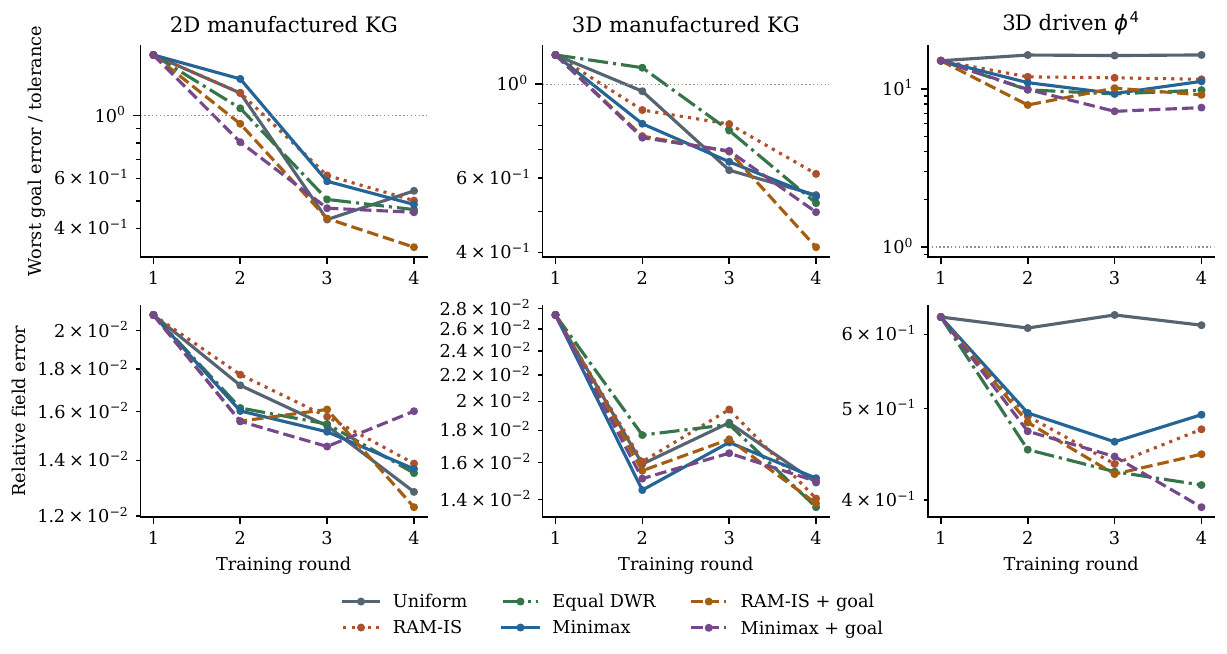}
\caption{Terminal prediction error (top) and relative space--time field error (bottom) at the four completed training rounds. Each point is a median over five matched seeds. The dotted line marks simultaneous attainment of all three sensor tolerances.}
\label{fig:training}
\end{figure}
\begin{table}[htbp]
\centering
\small
\caption{Final-round error medians and interquartile intervals across five matched seeds. Goal errors are normalized by the prescribed tolerance.}
\label{tab:end}
\begin{tabular}{llrr}
\toprule
Benchmark & Proposal & Worst goal error & Relative field error\\
\midrule
2D manufactured KG & Uniform & 0.542 [0.447, 0.579] & 0.0128 [0.0123, 0.0149]\\
 & RAM--IS & 0.501 [0.479, 0.637] & 0.0139 [0.013, 0.0148]\\
 & Equal DWR & 0.466 [0.357, 0.495] & 0.0135 [0.0133, 0.0146]\\
 & Minimax & 0.486 [0.223, 0.65] & 0.0137 [0.0133, 0.0154]\\
 & RAM--IS + goal & 0.343 [0.318, 0.353] & 0.0123 [0.0121, 0.0134]\\
 & Minimax + goal & 0.456 [0.437, 0.56] & 0.016 [0.012, 0.0161]\\
3D manufactured KG & Uniform & 0.547 [0.382, 0.754] & 0.0149 [0.0148, 0.0151]\\
 & RAM--IS & 0.614 [0.483, 0.674] & 0.0141 [0.014, 0.0156]\\
 & Equal DWR & 0.523 [0.394, 0.666] & 0.0136 [0.0129, 0.0169]\\
 & Minimax & 0.542 [0.518, 0.619] & 0.0151 [0.0143, 0.0154]\\
 & RAM--IS + goal & 0.411 [0.271, 0.599] & 0.0138 [0.0131, 0.0167]\\
 & Minimax + goal & 0.498 [0.445, 0.518] & 0.015 [0.0147, 0.0152]\\
3D driven $\phi^4$ & Uniform & 16.3 [16.2, 17.6] & 0.613 [0.582, 0.698]\\
 & RAM--IS & 11.5 [6.86, 13.9] & 0.476 [0.424, 0.494]\\
 & Equal DWR & 9.8 [8.66, 9.96] & 0.415 [0.39, 0.438]\\
 & Minimax & 11.1 [11, 12.6] & 0.493 [0.413, 0.499]\\
 & RAM--IS + goal & 9.15 [8.68, 10.7] & 0.447 [0.441, 0.448]\\
 & Minimax + goal & 7.6 [7.53, 8.09] & 0.393 [0.389, 0.427]\\
\bottomrule
\end{tabular}
\end{table}

\begin{table}[htbp]
\centering
\small
\caption{Matched wins among five seeds per benchmark. MM denotes Minimax, EQ denotes Equal DWR, RAM denotes RAM--IS, and $+$ denotes the goal penalty.}
\label{tab:paired}
\begin{tabular}{lrrrrr}
\toprule
Benchmark & \shortstack{MM\\vs RAM} & \shortstack{MM\\vs EQ} & \shortstack{MM$+$\\vs RAM$+$} & \shortstack{RAM$+$\\vs RAM} & \shortstack{MM$+$\\vs MM}\\
\midrule
2D manufactured KG & 3 & 3 & 1 & 5 & 2\\
3D manufactured KG & 2 & 2 & 1 & 4 & 4\\
3D driven $\phi^4$ & 3 & 1 & 4 & 3 & 5\\
\bottomrule
\end{tabular}
\end{table}

The two manufactured waves favor RAM--IS + goal after four rounds. On the driven wave, Minimax + goal has the lowest median receiver error among the six methods in Table~\ref{tab:end} (Fig.~\ref{fig:training}). The paired counts show how strongly the comparison depends on the equation. With a common penalty, Minimax beat RAM--IS at four of five seeds on the driven wave and at only one seed on each manufactured wave (Table~\ref{tab:paired}). Without the penalty, Minimax beat RAM--IS in \PairedPlainWins{} of \PairTotal{} pairs and Equal DWR in \PairedEqualWins{} of \PairTotal.

\begin{figure}[htbp]
\centering\includegraphics[width=.97\linewidth]{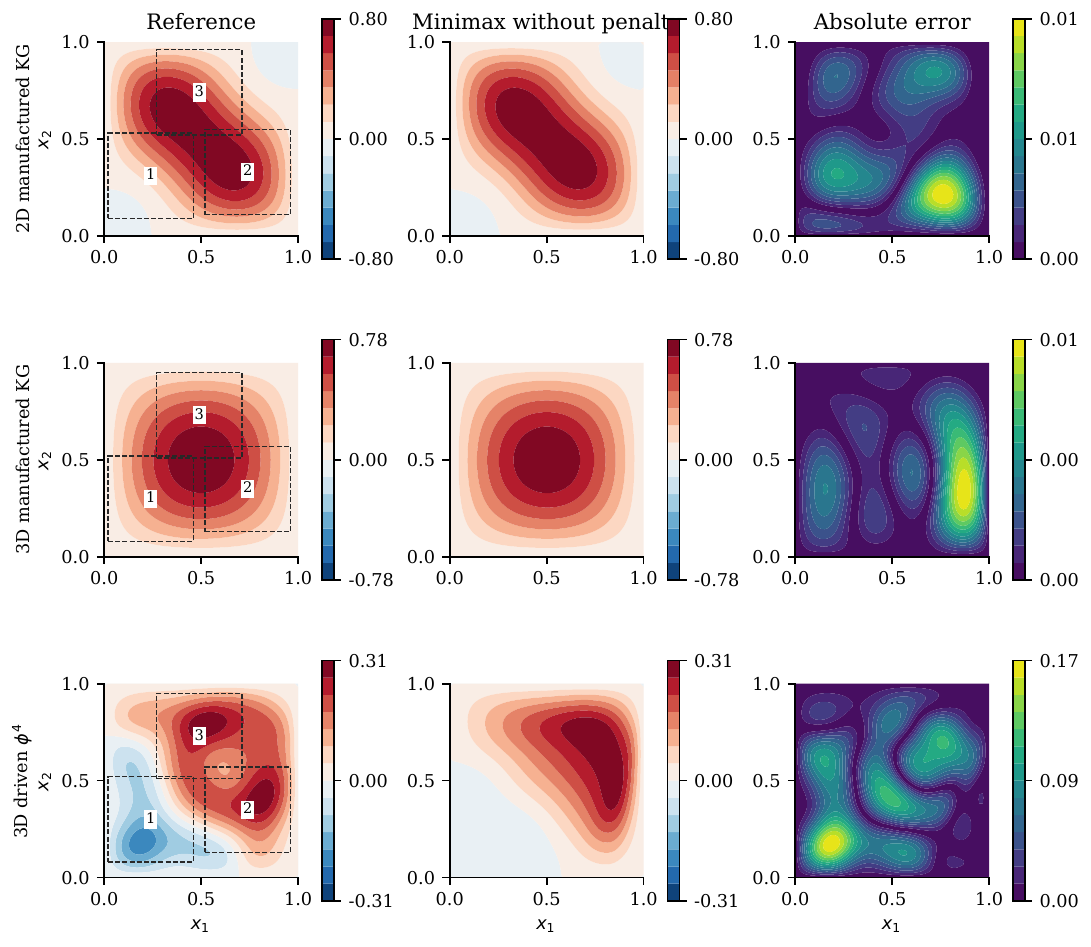}
\caption{Terminal fields at seed 1234. The 2D row shows the entire spatial domain. The 3D rows show the plane $x_3=0.5$. The prediction uses Minimax without a goal penalty. Numbered dashed rectangles in the reference panels mark the intersections of the receiver supports with the displayed spatial plane. Reference and prediction share a scale within each row. Absolute errors use their own scale.}
\label{fig:fields}
\end{figure}

On the driven wave the six median receiver errors span \DrivenRoundRange{} tolerance units, and the median field errors span \DrivenFieldRange. Even the smallest errors exceed the changes under reference refinement in Table~\ref{tab:ref}. Figure~\ref{fig:fields} shows terminal sections at seed 1234. The field metric also includes earlier times and the regions outside the plotted planes.

\begin{table}[htbp]
\centering
\small
\caption{Signed receiver-1 diagnostics at seed 1234 on common $2^{16}$ volume nodes. The four signed quantities are divided by $\tau_1$. The last column is the unexplained residual after subtracting the leading and nonlinear terms.}
\label{tab:dwrsplit}
\begin{tabular}{lrrrrr}
\toprule
Checkpoint & Nodes & $E_1$ & $\eta_1$ & Nonlinear & Remainder \\
\midrule
Manufactured, round 1 & 13 & -1.6265 & -1.5776 & $-8.12\times10^{-5}$ & -0.0487 \\
 & 21 & -1.6265 & -1.6063 & $-8.32\times10^{-5}$ & -0.0201 \\
 & 29 & -1.6265 & -1.6140 & $-8.36\times10^{-5}$ & -0.0123 \\
 & 37 & -1.6265 & -1.6169 & $-8.39\times10^{-5}$ & -0.0095 \\
Manufactured, final & 13 & -0.1939 & -0.1879 & $-2.21\times10^{-5}$ & -0.0060 \\
 & 21 & -0.1939 & -0.1897 & $-2.23\times10^{-5}$ & -0.0042 \\
 & 29 & -0.1939 & -0.1907 & $-2.24\times10^{-5}$ & -0.0032 \\
 & 37 & -0.1939 & -0.1907 & $-2.24\times10^{-5}$ & -0.0032 \\
Driven, RAM + goal & 13 & -8.6774 & -7.2909 & -0.0450 & -1.3415 \\
 & 21 & -8.6774 & -8.3732 & -0.0449 & -0.2592 \\
 & 29 & -8.6774 & -8.6952 & -0.0450 & 0.0628 \\
 & 37 & -8.6774 & -8.8292 & -0.0450 & 0.1969 \\
Driven, Minimax + goal & 13 & -8.0854 & -6.2788 & -0.0096 & -1.7969 \\
 & 21 & -8.0854 & -7.3813 & -0.0101 & -0.6940 \\
 & 29 & -8.0854 & -7.7050 & -0.0103 & -0.3701 \\
 & 37 & -8.0854 & -7.8419 & -0.0104 & -0.2331 \\
\bottomrule
\end{tabular}
\end{table}

How much of the signed receiver error does the leading DWR integral recover? For both 3D problems we evaluated $E_i$, $\eta_i$ and the nonlinear correction $-\int_Q R\widetilde z_i$ at trained checkpoints. We retained the terminal quadrature used for the receiver errors and integrated over space and time with nested sets of $2^{14}$ and $2^{16}$ scrambled Sobol points. At these points we used the analytic manufactured field or the 65-node driven-wave reference. We evaluated the polynomial remainder directly to avoid subtracting nearly equal reaction terms.

Table~\ref{tab:dwrsplit} includes the training grid (21 nodes per axis), the two grids used in the sampling study (13 and 29), and a finer grid (37). The last column combines adjoint and terminal trace defects with quadrature error and, for the driven wave, forward reference error. Separating the defects through classical second derivatives would require a smoother reconstruction than the multilinear interpolant used for sampling.
With 37 nodes per axis and seed 1234, receiver 1 on the manufactured wave had a first-round error of $-1.626$ tolerance units. The leading term was $-1.617$ and the nonlinear correction was $-8.39\times10^{-5}$. For the final Minimax + goal network on the driven wave, the corresponding values were $-8.085$, $-7.842$ and $-0.010$, leaving $-0.233$ unexplained. The driven case was also more sensitive to volume quadrature. Across channels and grids, increasing the number of integration points changed the leading term by a median absolute amount of 0.505 in the driven problem and 0.013 in the manufactured problem.

At the final Minimax + goal checkpoint the training grid gives a leading term of $-7.381$. Refining to 37 nodes brings it closer to the measured error, with little change in the nonlinear term. The RAM--IS + goal remainder changes sign under refinement. An increase in resolution can thus change the apparent size and even the sign of the unexplained error for a fixed prediction.

\begin{table}[htbp]
\centering
\small
\caption{Signed terminal errors on the driven 3D $\phi^4$ benchmark at round four, in tolerance units. Columns within each method correspond to the same three fixed sensor windows.}
\label{tab:receiver}
\begin{tabular}{rrrrrrr}
\toprule
 & \multicolumn{3}{c}{RAM--IS + goal} & \multicolumn{3}{c}{Minimax + goal} \\
\cmidrule(lr){2-4}\cmidrule(lr){5-7}
Seed & Sensor 1 & Sensor 2 & Sensor 3 & Sensor 1 & Sensor 2 & Sensor 3 \\
\midrule
1234 & -8.68 & -0.41 & -1.55 & -8.09 & -1.56 & +7.30 \\
2025 & -9.15 & -0.31 & +5.34 & -7.60 & +6.10 & +0.76 \\
2026 & -10.73 & -0.66 & -5.29 & -7.53 & +0.59 & -2.34 \\
3141 & -7.43 & +8.53 & +2.75 & -9.02 & +1.04 & -2.19 \\
4111 & -12.73 & +7.88 & +4.33 & -7.31 & +3.38 & +1.48 \\
\bottomrule
\end{tabular}
\end{table}

The signed errors in Table~\ref{tab:receiver} reveal a systematic feature that the maximum absolute error obscures.

Both penalized methods overpredict receiver 1 at all five seeds. This receiver has the largest absolute error in every Minimax run and in four RAM--IS runs. At seed 3141 the largest RAM--IS error occurs at receiver 2. A change in the limiting receiver can therefore reverse a comparison based on a single window.

The allocation sees only the residuals and adjoints at the current checkpoint. Once the optimizer updates the field, it also changes the potential for the next backward solve. Even within a round, the gradient of \eqref{eq:loss} depends on $\nabla_\theta r_\theta^2$. The sampling scores contain no such derivative. The fixed-pool ranking therefore gives limited guidance about which receiver will have the largest error at the end of training.

\subsection{Residual budgets and longer training}
\begin{figure}[htbp]
\centering\includegraphics[width=\linewidth]{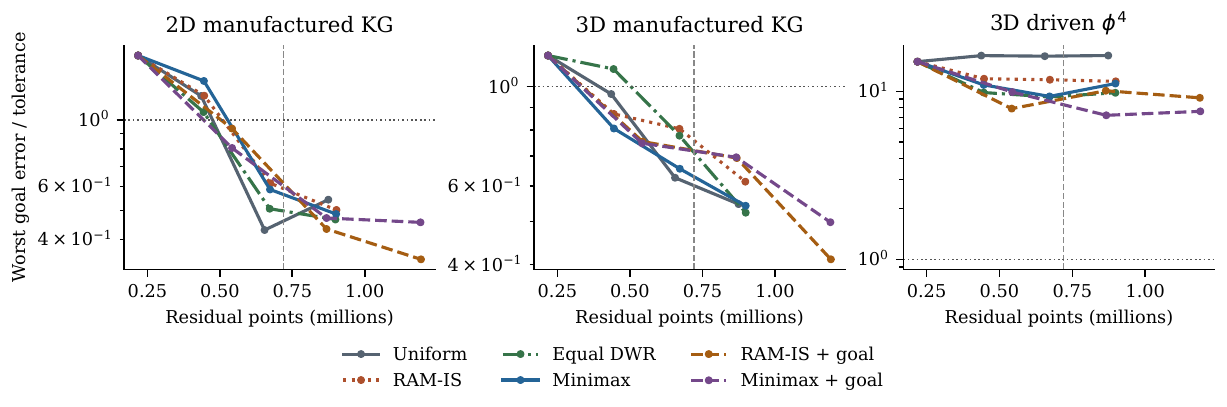}
\caption{Median terminal error versus median cumulative residual point count at each round. The vertical line marks the budget in Table~\ref{tab:work}. The markers are observed round endpoints. A dotted horizontal line marks the prescribed tolerance. Figure~\ref{fig:serialcost} shows the monitored intra-round checkpoints for the serial 3D follow-up.}
\label{fig:work}
\end{figure}
\begin{table}[htbp]
\centering
\small
\caption{Primary training under the 720,000-point ceiling. Each trajectory contributes its last feasible round. Entries give median worst goal error / median relative field error.}
\label{tab:work}
\begin{tabular}{lrrr}
\toprule
Proposal & 2D manufactured KG & 3D manufactured KG & 3D driven $\phi^4$\\
\midrule
Uniform & 0.43 / 0.0154 & 0.626 / 0.0185 & 16.2 / 0.629\\
RAM--IS & 0.615 / 0.0158 & 0.805 / 0.0194 & 11.7 / 0.437\\
Equal DWR & 0.506 / 0.0155 & 0.777 / 0.0184 & 9.27 / 0.429\\
Minimax & 0.586 / 0.0151 & 0.656 / 0.0172 & 9.33 / 0.461\\
RAM--IS + goal & 0.935 / 0.0156 & 0.754 / 0.0156 & 7.89 / 0.484\\
Minimax + goal & 0.806 / 0.0156 & 0.748 / 0.0151 & 9.9 / 0.473\\
\bottomrule
\end{tabular}
\end{table}

At a ceiling of 720,000 residual evaluations we take the last completed round of each run (Fig.~\ref{fig:work}). Uniform sampling gives the smallest median terminal error for both manufactured waves. On the driven wave the ranking of the two penalized methods reverses. At the selected checkpoint, RAM--IS + goal has a median error of 7.89 and Minimax + goal has 9.90, compared with 9.15 and 7.60 at round four (Table~\ref{tab:work}).

\begin{table}[htbp]
\centering
\small
\caption{Rounds available under the common ceiling of 720,000 residual point evaluations. Work ranges span the three cases and five seeds for each method.}
\label{tab:observed-rounds}
\begin{tabular}{lrr}
\toprule
Proposal & Retained round & Range of residual evaluations \\
\midrule
Uniform & 3 & 653,184--661,248 \\
RAM--IS & 3 & 669,568--674,176 \\
Equal DWR & 3 & 669,568--674,176 \\
Minimax & 3 & 669,568--674,176 \\
RAM--IS + goal & 2 & 540,416--544,384 \\
Minimax + goal & 2 & 540,416--544,896 \\
\bottomrule
\end{tabular}
\end{table}

The extra quadrature in \eqref{eq:penalty} leaves room for two complete rounds under this ceiling. All unpenalized runs reach round three (Table~\ref{tab:observed-rounds}). An L-BFGS stage of 28 iterations took 29--32 closure calls, so even runs with the same iteration count consumed different numbers of residual evaluations.

The counter gives equal weight to a candidate score and a residual evaluation followed by parameter backpropagation. It also omits adjoint marching and interpolation. We measure these costs separately in the serial experiment below. A comparison with a conventional solver would also require matching the target accuracy \cite{grossmann}. Here the finite-difference solution supplies the reference field.

\IfFileExists{table_extended.tex}{

\begin{table}[htbp]
\centering
\small
\caption{Budget sensitivity for the 3D driven wave. Primary and longer schedules use the same points per round and the same network family. The longer schedule uses six rounds, 260 Adam updates and at most 45 L-BFGS iterations per round.}
\label{tab:extended}
\begin{tabular}{rlrrrr}
\toprule
Seed & Method & Primary goal & Longer goal & Primary field & Longer field\\
\midrule
1234 & RAM--IS + goal & 8.68 & 7.99 & 0.447 & 0.411\\
1234 & Minimax + goal & 8.09 & 5.7 & 0.383 & 0.378\\
2025 & RAM--IS + goal & 9.15 & 10.6 & 0.448 & 0.452\\
2025 & Minimax + goal & 7.6 & 13.5 & 0.427 & 0.492\\
3141 & RAM--IS + goal & 8.53 & 13.9 & 0.407 & 0.52\\
3141 & Minimax + goal & 9.02 & 10.8 & 0.393 & 0.445\\
\bottomrule
\end{tabular}
\end{table}

Longer training reduced both the receiver and field errors for both penalized methods at seed 1234. At seeds 2025 and 3141 both errors increased (Table~\ref{tab:extended}). The longer schedule changes the number of refreshes as well as the work per round, so the three pairs cannot separate these effects. We used the same architecture and time formulation throughout. Residual adaptive networks \cite{pirate} and pseudo-time stepping \cite{wangpseudo} would change the training dynamics independently of the sampling rule.
}{}

\subsection{Matched training times and penalty sensitivity}\label{sec:serial}
\begin{table}[htbp]
\centering
\small
\caption{Serial 3D driven-wave comparisons at four rounds and at a common time ceiling within each seed. Entries are five-seed medians except the number of runs attaining all three tolerances. Superscript $B$ indicates the common-time comparison.}
\label{tab:serial}
\begin{tabular}{lrrrrrr}
\toprule
Proposal & $E_{\max}$ & $E_{\rm field}$ & Passes & Time (s) & $E_{\max}^{B}$ & $E_{\rm field}^{B}$ \\
\midrule
RAM--IS + goal & 9.15 & 0.447 & 0/5 & 26.43 & 9.39 & 0.427 \\
Equal DWR + goal & 5.93 & 0.416 & 0/5 & 26.11 & 5.93 & 0.416 \\
Equal RMS + goal & 7.52 & 0.415 & 0/5 & 26.37 & 7.65 & 0.413 \\
Minimax + goal & 7.60 & 0.393 & 0/5 & 26.50 & 8.10 & 0.393 \\
\bottomrule
\end{tabular}
\end{table}

\begin{table}[htbp]
\centering
\small
\caption{Paired changes in round-four 3D driven-wave errors, computed as Minimax + goal minus the indicated comparator with the same penalty and seed. Each pair of columns gives target and field error differences.}
\label{tab:serialpairs}
\begin{tabular}{rrrrrrr}
\toprule
Seed & RAM $\Delta E$ & RAM $\Delta F$ & DWR $\Delta E$ & DWR $\Delta F$ & RMS $\Delta E$ & RMS $\Delta F$ \\
\midrule
1234 & -0.59 & -0.065 & +2.79 & +0.032 & +0.56 & -0.015 \\
2025 & -1.55 & -0.021 & -1.61 & -0.002 & -2.70 & -0.113 \\
3141 & +0.49 & -0.014 & +3.10 & -0.023 & +4.80 & -0.022 \\
2026 & -3.20 & -0.013 & +4.98 & +0.065 & +0.30 & +0.021 \\
4111 & -5.42 & -0.102 & -2.33 & -0.075 & -2.96 & -0.029 \\
\bottomrule
\end{tabular}
\end{table}

\begin{figure}[htbp]
\centering\includegraphics[width=.96\linewidth]{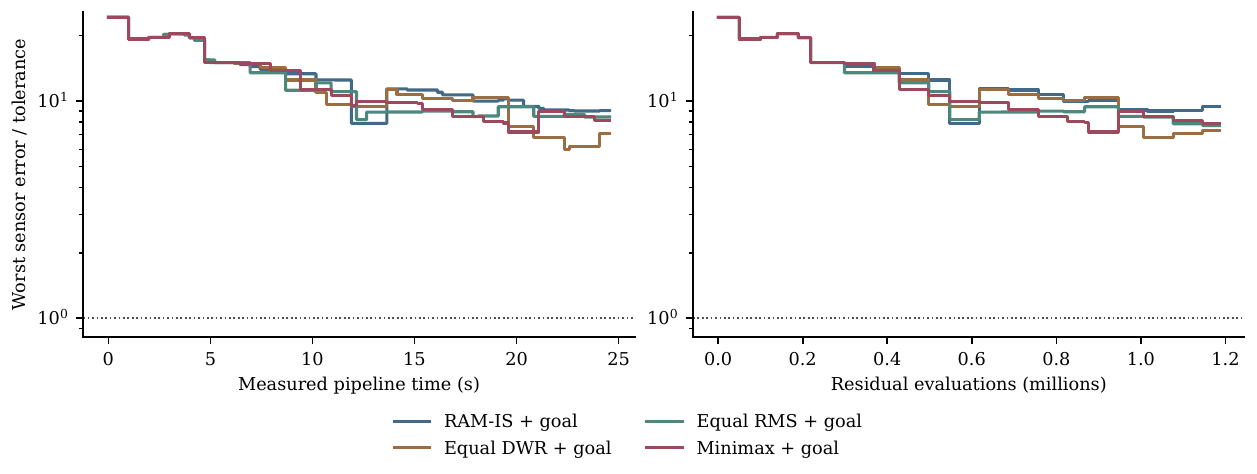}
\caption{Driven 3D wave with the same goal penalty for all four proposals. For each budget, the latest observed checkpoint at or below the budget is selected within each seed, and the curve reports the median of the five errors. The dotted horizontal line marks simultaneous attainment of the three prescribed tolerances. The monitored runs record intermediate Adam iterates and the end of each L-BFGS stage.}
\label{fig:serialcost}
\end{figure}

With all four methods using the goal penalty, the answer depends on which error we measure (Fig.~\ref{fig:serialcost}). Equal DWR gave the lowest median maximum receiver error under both budgets. Minimax gave the lowest median field error, 0.393 in both comparisons (Table~\ref{tab:serial}). The paired differences in Table~\ref{tab:serialpairs} show how often these median rankings held for individual seeds.

\begin{table}[htbp]
\centering
\small
\setlength{\tabcolsep}{5pt}
\caption{Measured components in seconds across four rounds, reported as medians of five runs. The last column sums other preparation, PDE residual forward work, shared parameter backpropagation, and other optimizer work.}
\label{tab:serialtime}
\begin{tabular}{lrrrrrrr}
\toprule
Proposal & Potential & March & Scores & Interp. & Allocate & Goal fwd. & Fit + prep. \\
\midrule
RAM--IS + goal & 0.62 & 0.04 & 0.21 & 0.00 & 0.00 & 3.11 & 22.44 \\
Equal DWR + goal & 0.61 & 0.04 & 0.21 & 0.03 & 0.00 & 3.08 & 22.15 \\
Equal RMS + goal & 0.63 & 0.04 & 0.21 & 0.03 & 0.00 & 3.10 & 22.35 \\
Minimax + goal & 0.62 & 0.04 & 0.21 & 0.03 & 0.05 & 3.13 & 22.43 \\
\bottomrule
\end{tabular}
\end{table}

The median time spent solving the Minimax allocation was 0.05 s out of 26.50 s (Table~\ref{tab:serialtime}). The forward evaluation of the goal penalty alone took 3.13 s. Each proposal requires the same three backward adjoint solves for this penalty. Adding receivers would increase both the number of adjoint solves and the dimension of the dual, so these timings apply to the three-window CPU experiment.

At four rounds Minimax + goal reduced the maximum receiver error in four of five pairs against RAM--IS + goal and two of five against each of the two equal-weight rules. Under the common time limit, the median maximum error was 5.93 for Equal DWR + goal and 8.10 for Minimax + goal. The selected checkpoints left a median of 0.72~s unused. All 20 four-round runs exceeded at least one receiver tolerance, so these timings give no estimate of the time needed to meet all three.

\begin{table}[htbp]
\centering
\small
\caption{Round-four sensitivity of Minimax + goal. The three target-error and three field-error columns correspond to $\gamma=2.5\times10^{-4}$, $5\times10^{-4}$ and $10^{-3}$, respectively.}
\label{tab:penalty}
\begin{tabular}{rrrrrrr}
\toprule
Seed & $E_{\rm low}$ & $E_{\rm base}$ & $E_{\rm high}$ & $F_{\rm low}$ & $F_{\rm base}$ & $F_{\rm high}$ \\
\midrule
1234 & 8.00 & 8.09 & 9.72 & 0.410 & 0.383 & 0.467 \\
2025 & 11.27 & 7.60 & 10.10 & 0.470 & 0.427 & 0.449 \\
3141 & 10.00 & 9.02 & 6.25 & 0.434 & 0.393 & 0.369 \\
\bottomrule
\end{tabular}
\end{table}

We also varied $\gamma$ for Minimax on the same three seeds while keeping the architecture and training schedule fixed.
In order of increasing $\gamma$, the median maximum receiver errors were 10.00, 8.09 and 9.72 tolerance units (Table~\ref{tab:penalty}). The middle value gave the smallest median on these three seeds. An independent set of seeds would be needed to assess that choice after tuning.

\begin{table}[htbp]
\centering
\small
\caption{Round-four medians with the 65- and 81-node driven-wave references. The same neural models, held-out points, and window integrals are used for both references.}
\label{tab:refnew}
\begin{tabular}{lrrrr}
\toprule
Proposal & $E_{65}$ & $E_{81}$ & $F_{65}$ & $F_{81}$ \\
\midrule
RAM--IS + goal & 9.15 & 9.18 & 0.4474 & 0.4474 \\
Equal DWR + goal & 5.93 & 5.96 & 0.4159 & 0.4159 \\
Equal RMS + goal & 7.52 & 7.55 & 0.4148 & 0.4149 \\
Minimax + goal & 7.60 & 7.63 & 0.3930 & 0.3932 \\
\bottomrule
\end{tabular}
\end{table}

To check whether the ranking depends on the numerical reference, we evaluated the same final networks again with 81 nodes per axis and the same time-step ratio (Table~\ref{tab:refnew}).
The relative field change was 0.162\%. The three reference readings shifted by $-0.028$, $+0.004$ and $-0.005$ tolerance units. The order of the four median receiver errors was unchanged. Equal DWR + goal still ranked first, with its median moving from 5.93 to 5.96.

\section{Conclusions}\label{sec:summary}
A single sample can serve several terminal observations if the allocation accounts for how strongly each receiver responds to the local residual. We used the prescribed tolerances to put these responses on a common scale and minimized the largest channel second moment. The dual gap measures how closely the numerical solver attains that minimum for the computed adjoints. The perturbation estimate addresses a separate question, namely how much the allocation can deteriorate when those adjoints change.

The advantage over uniform sampling was greatest for the driven wave. On the final Minimax pools the median worst second moment was 3.3\% of the uniform value, compared with 29.3\% and 15.7\% for the manufactured waves in two and three dimensions. At 384 draws per batch, the 90th percentile of the largest absolute integration error was about one fifth of the uniform value across all three sources of checkpoints. Equal RMS gave similar tail errors. For these three receivers, equal weights on the squared scores already captured much of the benefit of the adjoints.

Receiver 1 illustrates why integration accuracy and prediction accuracy can diverge. For the driven wave at seed 1234, refining the adjoint from 21 to 37 nodes per axis moved the leading Minimax + goal estimate from $-7.381$ to $-7.842$ tolerance units. The predicted field was the same in both calculations, with a signed error of $-8.085$. A better resolved adjoint accounted for more of the error in a reading that the network still overpredicted.

In the serial comparison, Equal DWR with the goal penalty gave the lowest median maximum receiver error (5.93 tolerance units) at four rounds and under the common time limit. Minimax with that penalty gave the lowest median field error (0.393). The allocation solve took a median of 0.05~s in a four-round run lasting a median of 26.50~s. None of the 20 runs met all three tolerances. These results support using the minimax rule when the aim is to control the worst second moment of several integrals estimated from shared draws. For terminal prediction, the choice of sampling rule still depends on which errors matter at the available training budget.

\appendix
\section{Source, identity and allocation checks}\label{sec:check}
In both manufactured dimensions, differentiating \eqref{eq:exact} with automatic differentiation and comparing it with the supplied analytic forcing gives a maximum sampled residual below $6\times 10^{-14}$. Separate checks test the initial displacement, initial velocity and every spatial face. For the signed identity, let $B(\bm x)=\prod_j x_j(1-x_j)$, $u=0.3s^2B$, $v=0.1s^2B$ and $G(u)=u^3$. Choose $z=[0.7(1-s)+0.2(1-s)^2]B$ and $\psi=6^dB$. The terminal derivative deliberately differs from $-\psi$. Tensor-product Gaussian integration yields closure within $3\times10^{-19}$ in the two tested dimensions in double precision. This tests all three correction terms with a smooth reconstruction.

For the polynomial test the terminal derivative is $-0.7B$, so the trace mismatch is $(6^d-0.7)B$. The test exercises this term together with the nonlinear and interior corrections. It checks implementation of the identity. Assessing a trained approximation additionally requires information on residual sampling and stability \cite{dryck}. For a hyperbolic example involving the network architecture, see Qian et al.~\cite{qianhl}.

We also compare the dual routine with a direct constrained epigraph optimization on fifteen synthetic pools containing two, three, or five channels. The largest objective difference, relative to the uniform objective on that pool, is below $6\times10^{-7}$. The checks include zero entries and the all-zero case. The numerical benchmarks use three observations. A larger sensor array would require additional validation of both the simplex solver and the adjoint cost.

For the centered objective in \eqref{eq:variance_dual} we repeated the epigraph comparison on 15 synthetic pools with two, three or four channels. The largest absolute difference, normalized by the uniform centered objective, was $2.96\times10^{-7}$. The all-zero test also verifies the uniform fallback and the zero-gap convention in Algorithm~\ref{alg:allocation}.

\section*{Acknowledgments}
I would like to thank Professor Xianming Gu for his guidance on this work.

\bibliographystyle{jcp-compact-num}
\bibliography{references}
\end{document}